\documentclass[12pt]{article}

\usepackage[utf8]{inputenc}
\usepackage[T1]{fontenc}
\usepackage[english]{babel}
\usepackage{geometry}
\usepackage{setspace}
\usepackage{amsmath, amssymb}
\usepackage{booktabs}
\usepackage{array}
\usepackage{tikz}
\usetikzlibrary{arrows.meta, positioning}
\usepackage[colorlinks=true, linkcolor=blue, citecolor=blue, urlcolor=blue]{hyperref}

\title{\textbf{Hamilton--Jacobi Approach to Cosmological Dynamics:\\ Ensemble Parametrization and Asymptotic Regimes of Dark Matter and Dark Energy}}

\author{Elmira A. Isayeva\\[0.5em]
\small\textit{Institute of Physics, Ministry of Science and Education of the Republic of Azerbaijan,}\\
\small\textit{131 H. Javid Ave., AZ1143 Baku, Azerbaijan}\\
\small\textbf{E-mail:} \texttt{e.isayeva@physics.science.az}}

\date{}

\begin{document}

\maketitle

\begin{abstract}
We develop an analytical-mechanical approach to large-scale cosmological evolution based on the complete integral of the Hamilton--Jacobi equation. Building on the tradition of Newtonian cosmology (Milne, 1934; McCrea \& Milne, 1934) and the relativistic Hamilton--Jacobi formalism (Salopek \& Bond, 1990; Liddle et al., 1994), we parametrize the non-additive separation constants in terms of structural characteristics of a cosmic ensemble of $N$ sources: the number of gravitationally binding components $N_1$ (associated with gravitating and dark matter), the number of unbound degrees of freedom $N_2$ (associated with cosmic expansion and dark energy), and a state energy parameter $\alpha$ governing the state ray on the dark-matter--dark-energy plane. In the asymptotic free-expansion regime ($V \to 0$), we derive an exact analytical expression for $\alpha(N_1, N_2, \mathbf{r}, t)$ and analyze four limiting cosmological regimes ($\alpha \to 0$): the pre-Big-Bang massless state ($N = 0$), the initial Big Bang singularity ($\mathbf{r} \to 0$), the ultrarelativistic photonic limit ($m \to 0$), and the asymptotic de Sitter expansion as $t \to \infty$.
\end{abstract}


\vspace{1em}

\section{Introduction}

A central challenge of contemporary theoretical cosmology is to construct a unified mathematical description of two opposing dynamical tendencies governing the large-scale evolution of the universe: gravitational attraction and structure formation driven by baryonic and \textbf{dark matter}, and accelerated metric expansion driven by \textbf{dark energy} (Riess et al., 1998; Perlmutter et al., 1999; Planck Collaboration, 2020).

As early as the 1930s, Edward Milne and William McCrea (Milne, 1934; McCrea \& Milne, 1934) demonstrated that the core dynamical equations of homogeneous and isotropic Friedmann cosmology admit a rigorous formulation within classical Newtonian mechanics for a test particle moving in a self-gravitating medium. In subsequent decades, the Hamilton--Jacobi formalism became a standard analytical tool in inflationary and quantum cosmology for investigating phase-space trajectories and asymptotic attractors (Salopek \& Bond, 1990; Liddle et al., 1994; Townsend, 2007).

In the present study---developing an earlier preliminary sketch by the author (Isayeva, 2025)---we propose a structural-ensemble interpretation of the arbitrary separation constants appearing in the complete integral of the Hamilton--Jacobi equation. Rather than treating these parameters purely as kinematical constants, we associate them with the structural composition of the cosmic environment: the number of gravitationally binding sources $N_1$ and the number of unbound expanding degrees of freedom $N_2$. This parametrization yields an explicit analytical expression for the effective state energy $\alpha$ and classifies the asymptotic transitions among matter, radiation, and vacuum-dominated expansion.

\section{The Hamilton--Jacobi Complete Integral and Ensemble Parametrization}

Consider a test body of mass $m$ moving in an effective potential field $V(x,y,z,t)$ generated by the large-scale distribution of cosmic matter. In classical analytical mechanics (Landau \& Lifshitz, 1976; Arnold, 1989), the action function $S(x,y,z,t)$ obeys the time-dependent Hamilton--Jacobi equation:
\begin{equation}\label{eq:hj_time}
\frac{1}{2m}\left[ \left(\frac{\partial S}{\partial x}\right)^2 + \left(\frac{\partial S}{\partial y}\right)^2 + \left(\frac{\partial S}{\partial z}\right)^2 \right] + V(x,y,z,t) = -\frac{\partial S}{\partial t},
\end{equation}
where the canonical momentum components at $(x,y,z,t)$ are given by $\mathbf{p} = m\mathbf{v} = \nabla S$. By Jacobi's theorem, if a complete integral $S(x,y,z,t;\gamma_1,\gamma_2,\gamma_3)$ depending on three independent non-additive constants $(\gamma_1,\gamma_2,\gamma_3)$ is known, the trajectory and time evolution are determined by
\begin{equation}\label{eq:jacobi_theorem}
\frac{\partial S}{\partial \gamma_1} = a, \qquad \frac{\partial S}{\partial \gamma_2} = b, \qquad \frac{\partial S}{\partial \gamma_3} = c,
\end{equation}
where $(a,b,c)$ are secondary constants fixed by initial conditions.

Let the cosmic environment surrounding the test body consist of $N$ effective dynamical sources partitioned into two complementary subsets:
\begin{enumerate}
    \item $N_1$: gravitationally binding (attractive) sources associated with baryonic and \textbf{dark matter} (the bound regime);
    \item $N_2$: unbound (dispersive or freely expanding) degrees of freedom associated with \textbf{dark energy} (the escape regime).
\end{enumerate}

\begin{figure}[htbp]
\centering
\begin{tikzpicture}[scale=1.05, >=Stealth]
  \draw[->, thick] (0,0) -- (5.5,0) node[right, font=\small] {Dark Energy ($N_2$, unbound)};
  \draw[->, thick] (0,0) -- (0,4.8) node[above, font=\small] {Dark Matter ($N_1$, binding)};
  \draw[dashed, gray] (0,4.0) -- (4.0,0);
  \node[left, font=\scriptsize] at (0,4.0) {$N$};
  \node[below, font=\scriptsize] at (4.0,0) {$N$};
  \draw[very thick, blue!80!black] (0,0) -- (4.6,2.3) node[above right, font=\scriptsize, align=left] {\textbf{Cosmic State Ray}\\(Present accelerated epoch: $0^\circ < \theta < 45^\circ$)};
  \fill[red!80!black] (2.67,1.33) circle (2.5pt);
  \draw[dotted, thick] (2.67,0) -- (2.67,1.33) -- (0,1.33);
  \node[below, font=\scriptsize] at (2.67,0) {$N_2$};
  \node[left, font=\scriptsize] at (0,1.33) {$N_1$};
  \draw[->, red!70!black] (1.1,0) arc (0:26.5:1.1);
  \node[font=\scriptsize, red!70!black] at (1.35,0.28) {$\theta$};
\end{tikzpicture}
\caption{Geometric representation of the cosmic state ray on the dark-matter--dark-energy plane $(N_1, N_2)$. Vertical dominance ($N_1 \to N$) represents strong gravitational binding, whereas horizontal dominance ($N_2 \to N$) represents pure cosmological expansion.}
\label{fig:state_ray}
\end{figure}
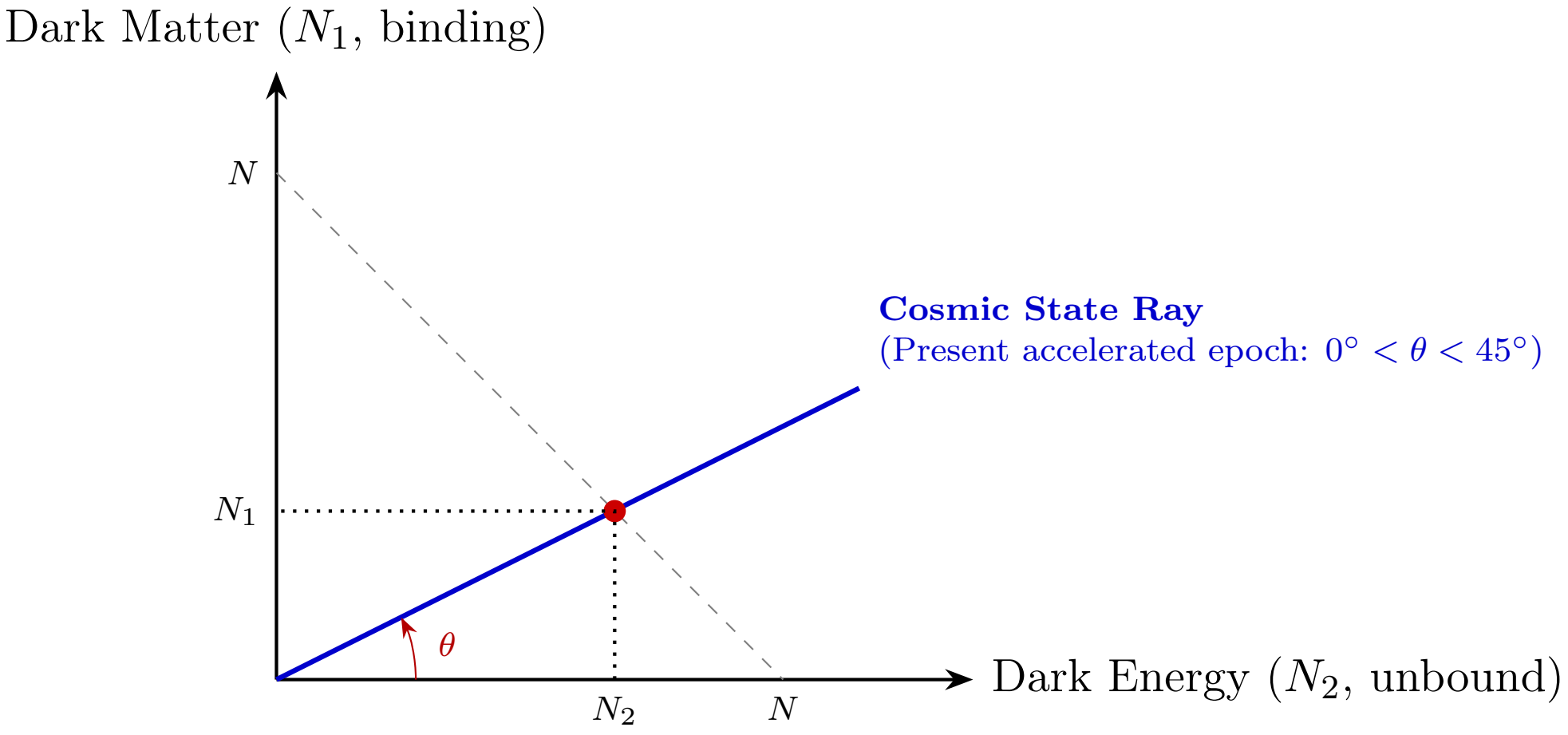

On the two-dimensional state plane $(N_1, N_2)$ (Fig.~\ref{fig:state_ray}), the instantaneous cosmological regime is represented by a state ray inclined at angle $\theta$:
\begin{itemize}
    \item The vertical axis ($N_2 = 0$, $N_1 = N$) corresponds to maximal gravitational binding (the collapse or black-hole limit).
    \item The horizontal axis ($N_1 = 0$, $N_2 = N$) corresponds to complete dynamical decoupling and pure cosmic expansion (the dark-energy limit).
\end{itemize}
In the current epoch of accelerated cosmic expansion, dark energy dominates over matter ($N_2 > N_1$), yet gravitational binding remains non-zero ($N_1 > 0$), placing the cosmic state ray in the sector $0^\circ < \theta < 45^\circ$.

We identify the primary separation constants with the ensemble parameters $(N_1, N_2)$ and an effective state energy parameter $\alpha$:
\begin{equation}
S = S(x,y,z,t; N_1, N_2, \alpha).
\end{equation}
Here $N_1$ governs spatial localization and potential interaction $V$, $N_2$ governs kinetic freedom $K = \frac{1}{2}mv^2$, and $\alpha$ plays the role of the conserved total effective energy $E = K + V$ along a stationary state ray. When $\partial V/\partial t = 0$, $\alpha = \text{const}$ and the action separates as
\begin{equation}
S(x,y,z,t; N_1, N_2, \alpha) = -\alpha t + S_1(x,y,z; N_1, N_2, \alpha).
\end{equation}
Substituting this ansatz into Eq.~(\ref{eq:hj_time}) yields the time-independent Hamilton--Jacobi equation
\begin{equation}\label{eq:hj_reduced}
\frac{1}{2m}\left[ \left(\frac{\partial S_1}{\partial x}\right)^2 + \left(\frac{\partial S_1}{\partial y}\right)^2 + \left(\frac{\partial S_1}{\partial z}\right)^2 \right] + V(x,y,z) = \alpha,
\end{equation}
while Jacobi's conditions (\ref{eq:jacobi_theorem}) take the form
\begin{equation}\label{eq:jacobi_reduced}
\frac{\partial S_1}{\partial N_1} = a, \qquad \frac{\partial S_1}{\partial N_2} = b, \qquad \frac{\partial S_1}{\partial \alpha} = t - t_0.
\end{equation}
Thus $(a,b)$ select a specific spatial trajectory within the dynamical class specified by $(N_1, N_2)$, whereas $t_0$ fixes the origin of cosmic time along that trajectory.

\section{Asymptotic Free-Expansion Regime ($V = 0$) and Four Cosmological Limits}

Consider an asymptotic late-time epoch or locally homogeneous region in which gravitational binding becomes negligible ($V \to 0$) compared to dark-energy-driven expansion. Equation~(\ref{eq:hj_reduced}) then reduces to the eikonal equation
\begin{equation}\label{eq:eikonal}
\left(\frac{\partial S_1}{\partial x}\right)^2 + \left(\frac{\partial S_1}{\partial y}\right)^2 + \left(\frac{\partial S_1}{\partial z}\right)^2 = 2m\alpha.
\end{equation}
Parametrizing the separation sphere by $N_1^2 + N_2^2 + N_3^2 = N^2$, with $N_3 = \sqrt{N^2 - N_1^2 - N_2^2}$ ($N_1^2 + N_2^2 \le N^2$), we obtain an exact complete integral:
\begin{equation}\label{eq:complete_integral}
S_1(x,y,z; N_1, N_2, \alpha) = \frac{\sqrt{2m\alpha}}{N}\left( N_1 x + N_2 y + \sqrt{N^2 - N_1^2 - N_2^2}\, z \right).
\end{equation}
Direct differentiation confirms that $(\nabla S_1)^2 = \frac{2m\alpha}{N^2}(N_1^2 + N_2^2 + N^2 - N_1^2 - N_2^2) = 2m\alpha$ identically.
Applying Jacobi's equations (\ref{eq:jacobi_reduced}) to (\ref{eq:complete_integral}) yields the spatial trajectory equations and the temporal evolution law:
\begin{align}
a &= \frac{\partial S_1}{\partial N_1} = \frac{\sqrt{2m\alpha}}{N}\left( x - \frac{N_1}{\sqrt{N^2 - N_1^2 - N_2^2}}\, z \right), \label{eq:traj_a}\\
b &= \frac{\partial S_1}{\partial N_2} = \frac{\sqrt{2m\alpha}}{N}\left( y - \frac{N_2}{\sqrt{N^2 - N_1^2 - N_2^2}}\, z \right), \label{eq:traj_b}\\
t - t_0 &= \frac{\partial S_1}{\partial \alpha} = \sqrt{\frac{m}{2\alpha}}\, \frac{N_1 x + N_2 y + \sqrt{N^2 - N_1^2 - N_2^2}\, z}{N}. \label{eq:time_law}
\end{align}
Squaring Eq.~(\ref{eq:time_law}) and solving for the state energy parameter $\alpha$, we obtain the central relation of the model:
\begin{equation}\label{eq:alpha_master}
\alpha = \frac{m}{2(t - t_0)^2}\left( \frac{N_1 x + N_2 y + \sqrt{N^2 - N_1^2 - N_2^2}\, z}{N} \right)^2 = \frac{m\, r_{\mathrm{eff}}^2}{2(t - t_0)^2},
\end{equation}
where $r_{\mathrm{eff}} = \mathbf{n}\cdot\mathbf{r}$ denotes the projection of the position vector onto the unit state direction $\mathbf{n} = (N_1, N_2, N_3)/N$.
Equation~(\ref{eq:alpha_master}) reveals \textbf{four distinct asymptotic limits} in which $\alpha \to 0$, signifying the vanishing of bound dynamical energy and the transition to a pure dark-energy or radiation-dominated state (summarized in Table~\ref{tab:limits}):

\begin{table}[htbp]
\centering
\caption{Four asymptotic cosmological limits corresponding to $\alpha \to 0$ in Eq.~(\ref{eq:alpha_master})}
\label{tab:limits}
\small
\begin{tabular}{p{2.0cm} p{3.1cm} p{3.5cm} p{5.2cm}}
\toprule
\textbf{Case} & \textbf{Condition} & \textbf{Cosmological Epoch} & \textbf{Physical Interpretation} \\
\midrule
\textbf{Case 1} & $N \to 0$ & Pre-Big-Bang vacuum & Absence of matter sources; arbitrary time parameter $t$ \\
\addlinespace
\textbf{Case 2} & $(x,y,z) \to (0,0,0)$ & Initial Big Bang singularity & Maximal spatial confinement ($r_{\mathrm{eff}} \to 0$) prior to cosmic inflation \\
\addlinespace
\textbf{Case 3} & $m \to 0$ & Radiation / photonic limit & Conversion of massive matter into massless radiation in finite time $t - t_0$ \\
\addlinespace
\textbf{Case 4} & $t \to \infty$ & Asymptotic de Sitter future & Decay $\alpha \propto (t-t_0)^{-2} \to 0$; complete dark-energy dominance \\
\bottomrule
\end{tabular}
\end{table}

\begin{enumerate}
\item \textbf{Case 1: $N \to 0$ (Pre-Big-Bang massless regime).} The vanishing of all effective matter sources corresponds to a pre-Big-Bang vacuum state prior to the emergence of baryonic and dark matter.
\item \textbf{Case 2: $(x,y,z) \to (0,0,0)$ (Initial Big Bang point).} All energy is concentrated within an arbitrarily small spatial volume ($r_{\mathrm{eff}} \to 0$). Upon expansion from this initial singularity, space, time, and ponderable matter emerge together, while the attractive dark-matter component ($N_1$) prevents the immediate dispersion of quarks and hadrons. Notably, in both Cases~1 and~2, $\alpha = 0$ holds for arbitrary values of the time interval $t - t_0$ (including $t = t_0$, finite $t$, and $t \to \infty$), reflecting the mutual interdependence of matter, space, and time.
\item \textbf{Case 3: $m \to 0$ (Ultrarelativistic photonic limit).} In the massless limit, a particle transitions into a quantum of radiation (photon). In the absence of a binding potential ($V=0$), the conversion of mass into radiation occurs over a finite cosmic interval $t - t_0$.
\item \textbf{Case 4: $t \to \infty$ (Asymptotic future evolution).} If massive matter does not convert into radiation within a finite time, then as $t \to \infty$ the state parameter decays as $\alpha \propto (t - t_0)^{-2} \to 0$. Gravitational binding asymptotically dilutes, driving the universe toward an empty de Sitter spacetime dominated exclusively by dark energy.
\end{enumerate}

\section{Discussion and Scope of the Model}
The analytical-mechanical model developed here does not replace general-relativistic Friedmann cosmology; rather, it offers a transparent \textbf{phase-space complement}:
\begin{itemize}
\item In standard $\Lambda$CDM cosmology, cosmic expansion is governed by the Friedmann equation $H^2 = \frac{8\pi G}{3}(\rho_m + \rho_r) + \frac{\Lambda c^2}{3}$. Within our ensemble parametrization, the balance between gravitating matter density $\rho_m$ and dark energy density $\rho_\Lambda$ is represented geometrically by the inclination of the state ray on the $(N_1, N_2)$ plane, while the transition from matter domination to dark-energy domination corresponds to the asymptotic decay $\alpha \propto t^{-2}$.
\item Because Eq.~(\ref{eq:hj_time}) employs a nonrelativistic kinetic term, the present formulation applies strictly to sub-horizon scales and asymptotic scaling regimes. Extending this ensemble parametrization to the relativistic Hamilton--Jacobi equation $g^{\mu\nu}\partial_\mu S \partial_\nu S = m^2 c^2$ in a Friedmann--Lema{\^\i}tre--Robertson--Walker (FLRW) metric represents a natural direction for future investigation.
\end{itemize}

\section{Conclusion}
By identifying the non-additive separation constants of Jacobi's complete integral with the gravitationally binding ($N_1$) and unbound ($N_2$) components of a cosmic ensemble, we have constructed an exact analytical framework linking classical Hamilton--Jacobi dynamics to large-scale cosmological regimes. In the free-expansion limit ($V \to 0$), the resulting state energy relation $\alpha = m r_{\mathrm{eff}}^2 / [2(t-t_0)^2]$ unifies four fundamental asymptotic limits---the pre-Big-Bang vacuum, the initial spatial singularity, the massless photonic limit, and the infinite-time de Sitter dark-energy attractor---within a single geometric picture.

\section*{Funding}
This research received no specific grant from any funding agency in the public, commercial, or not-for-profit sectors.

\section*{Competing Interests}
The author declares no competing interests.

\section*{Data Availability}
Data sharing is not applicable to this article as no new datasets were generated or analyzed during the current study.


\begin{thebibliography}{99}
\bibitem{Arnold1989}
Arnold, V. I. (1989). \textit{Mathematical Methods of Classical Mechanics} (2nd ed.). Springer.
\bibitem{DeBroglie1982}
de Broglie, L. (1982). \textit{Les incertitudes d'Heisenberg et l'interpr{\'e}tation probabiliste de la m{\'e}canique ondulatoire}. Gauthier-Villars.
\bibitem{Isayeva2007}
Isayeva, E. A. (2007). Entanglement in Schr{\"o}dinger experiment. \textit{Physics of Particles and Nuclei Letters}, 4(2), 184--188.
\bibitem{Isayeva2025}
Isayeva, E. A. (2025). A new view on cosmology by using Jacobi's equation from classical mechanics. \textit{Book of Abstracts, 9th International Conference MTP-2025: Modern Trends in Physics}, Baku, pp. 228--229.
\bibitem{Landau1976}
Landau, L. D., \& Lifshitz, E. M. (1976). \textit{Mechanics} (3rd ed.). Butterworth-Heinemann.
\bibitem{Liddle1994}
Liddle, A. R., Parsons, P., \& Barrow, J. D. (1994). Formalizing the slow-roll approximation in inflation. \textit{Physical Review D}, 50(12), 7222--7232.
\bibitem{McCrea1934}
McCrea, W. H., \& Milne, E. A. (1934). Newtonian universes and the curvature of space. \textit{Quarterly Journal of Mathematics}, 5(1), 73--80.
\bibitem{Milne1934}
Milne, E. A. (1934). A Newtonian expanding universe. \textit{Quarterly Journal of Mathematics}, 5(1), 64--72.
\bibitem{Perlmutter1999}
Perlmutter, S., et al. (1999). Measurements of $\Omega$ and $\Lambda$ from 42 high-redshift supernovae. \textit{The Astrophysical Journal}, 517(2), 565--586.
\bibitem{Planck2020}
Planck Collaboration. (2020). Planck 2018 results. VI. Cosmological parameters. \textit{Astronomy \& Astrophysics}, 641, A6.
\bibitem{Riess1998}
Riess, A. G., et al. (1998). Observational evidence from supernovae for an accelerating universe and a cosmological constant. \textit{The Astronomical Journal}, 116(3), 1009--1038.
\bibitem{Salopek1990}
Salopek, D. S., \& Bond, J. R. (1990). Nonlinear evolution of long-wavelength metric fluctuations in inflationary models. \textit{Physical Review D}, 42(12), 3936--3962.
\bibitem{Townsend2007}
Townsend, P. K. (2007). Hamilton--Jacobi mechanics from pseudo-supersymmetry. \textit{Classical and Quantum Gravity}, 25(4), 045017.
\end{thebibliography}
\end{document}